\documentclass[10pt]{amsart}
\usepackage[english]{babel}
\usepackage{fancyhdr}
\usepackage{amsmath}
\usepackage{amsfonts}
\usepackage{amssymb,enumerate}
\usepackage{amsthm}
\usepackage[nospace,noadjust]{cite}
\usepackage{comment}
\usepackage{color}
\usepackage{hyperref}
\usepackage{mathtools}
\usepackage{stmaryrd}
\usepackage{calrsfs}
\usepackage{caption}

\definecolor{linkgreen}{rgb}{0,0.45,0}

\newtheorem{Th}{Theorem}[section]
\newtheorem{Lm}[Th]{Lemma}
\newtheorem{Pro}[Th]{Proposition}
\newtheorem{Co}[Th]{Corollary}
\newtheorem{Qs}[Th]{Question}
\theoremstyle{definition}

\newtheorem{Ep}[Th]{Example}
\newtheorem{conjecture}[Th]{Conjecture}
\theoremstyle{remark}
\newtheorem{rk}[Th]{Remark}
\numberwithin{equation}{section}

\newcommand{\F}{\mathbb{F}}

\newcommand{\Q}{\mathbb{Q}}

\newcommand{\Z}{\mathbb{Z}}

\newcommand{\esym}[1]{\varepsilon_{#1}}
\DeclareMathOperator{\ord}{ord}

\DeclareMathOperator{\lc}{lc}
\DeclareMathOperator{\supp}{supp}

\hypersetup{
	pdftitle={On the Atomicity of Exponential Puiseux Algebras},
	colorlinks=true,
	linkcolor=linkgreen,
	citecolor=linkgreen,
	urlcolor=linkgreen
}


\begin{document}

\title{On the Atomicity of Exponential Puiseux Algebras}

\author{Mohamed Benelmekki}
\address{(Benelmekki) Department of Mathematics, Facult\'e des Sciences et Techniques,
Beni Mellal University, P.O. Box 523, Beni Mellal, Morocco}
\email{med.benelmekki@gmail.com}

\author{Brahim Boulayat}
\address{(Boulayat) Department of Mathematics and Computer Science, FPK,
Sultan Moulay Slimane University, P.O. Box 145, Khouribga, Morocco}
\email{boulayat.bra@gmail.com}

\author{Ali Tamoussit}
\address{(Tamoussit) Department of Mathematics, The Regional Center for Education and Training Professions Souss-Massa. Morocco}
\email{a.tamoussit@crmefsm.ac.ma; tamoussit2009@gmail.com}

\date{\today}
\begin{abstract}
Let $M_r := \langle r^n : n\in\mathbb{Z}_+ \rangle$, where $0\neq r\in\mathbb{Q}_{+}$, be the exponential Puiseux monoid generated by the powers of $r$. F.~Gotti conjectured that atomicity ascends from exponential Puiseux monoids to their associated monoid algebras over any field. The main contribution of this paper is a verification of this conjecture for every finitely generated field of characteristic zero. More precisely, we prove that the monoid algebra $K[M_r]$ is atomic for every $r \in ((0,1)\cap \mathbb{Q}) \setminus \mathbb{N}^{-1}$ and every finitely generated field $K$ of characteristic zero. We then strengthen this result by showing that every exponent-primitive element of $K[M_r]$ satisfies the bounded factorization property, namely, there is a bound on the length of any factorization into nonunits. This stronger property also holds for certain special elements when $K$ is an arbitrary field of characteristic zero. We also show that $L[M_r]$ is an atomic MCD domain for every purely transcendental extension $L$ of a finitely generated field of characteristic zero. On the positive-characteristic side, when $r = p/q$ with $q$ prime and $K$ is a perfect field of characteristic $q$, we show that every nonzero polynomial in $K[X]$ is atomic in $K[M_r]$, which implies that $K[M_r]$ is quasi-atomic.
\end{abstract}

\maketitle
\bigskip

\section{Introduction and preliminaries}\label{sec:intro}

Let $\mathbb{N}$, $\mathbb{Z}$, $\mathbb{Q}$, and $\mathbb{C}$ denote the positive integers, the integers, the rational numbers, and the complex numbers, respectively. Let $\mathbb{Z}_+$ and $\mathbb{Q}_+$ denote the monoids of non-negative integers and non-negative rational numbers, respectively. The subset $\left\{\frac{1}{n} : n \in \mathbb{N}\right\}$ of $\mathbb{Q}_+$ is denoted by $\mathbb{N}^{-1}$. Throughout this paper, all monoids are assumed to be commutative cancellative semigroups with identity.\medskip

A central problem in the factorization theory of monoid domains is to determine when a factorization property of a monoid $M$ transfers to its monoid algebra $K[M]$ over a field $K$. Among such properties, \emph{atomicity}, the condition that every nonunit element factors into irreducibles (atoms), is of fundamental importance, yet even it fails to ascend in general. The first examples of atomic monoids whose monoid algebras are not atomic were given by Coykendall and Gotti \cite{cg}: for every $n\ge2$ and every field $F$ of positive characteristic they constructed a torsion-free atomic monoid $M$ of rank $n$ such that $F[M]$ is not atomic, and they also gave a rank-one example over the field with two elements. Gotti and Rabinovitz \cite{gr} later constructed a rank-one torsion-free atomic monoid $M$ such that $F[M]$ is not atomic for any field $F$; in particular, atomicity does not ascend in characteristic zero either. Hence the implication
$$M \text{ atomic} \;\Longrightarrow\; K[M] \text{ atomic}$$
is false in general, and the focus shifts to identifying families of monoids for which the transfer does hold.

The monoids of interest here are the \emph{exponential Puiseux monoids} (also called \emph{multiplicatively cyclic} Puiseux monoids or cyclic rational semirings; see \cite[Definition~2.2]{CGG20})
$$M_r := \langle r^n : n\in\mathbb{Z}_+\rangle=\Big\{\sum_{j=0}^m n_j r^j:\ m\in\mathbb{Z}_+,\ n_j\in\mathbb{Z}_+\Big\}=\mathbb{Z}_+[r],$$
where $r>0$ is rational. Since their introduction in \cite{GG18b}, the monoids $M_r$ have served as standard examples of rank-one atomic monoids failing the ascending chain condition on principal ideals (ACCP), and their factorization theory has been further developed in \cite{ABP21,CGG20,hP20,JLZ23}. For $r \in ((0,1)\cap \mathbb{Q}) \setminus \mathbb{N}^{-1}$, the monoid $M_r$ is an atomic MCD monoid with $\mathcal{A}(M_r)=\{r^n:n\in\mathbb{Z}_+\}$; see \cite[Theorem~6.2]{GG18b} and \cite[Example~4.3]{GP23}. In \cite[Conjecture~4.11]{gotti}, Gotti conjectured that atomicity ascends from $M_r$ to its monoid algebra.

\begin{conjecture}[Gotti]\label{Conj:Gotti}
Let $K$ be a field and let $0\neq r\in\mathbb{Q}_{+}$. If $M_r$ is atomic, then $K[M_r]$ is an atomic domain.
\end{conjecture}

Note that only the values $r\in((0,1)\cap\mathbb Q)\setminus\mathbb N^{-1}$ are of interest in Conjecture~\ref{Conj:Gotti}. Indeed, if $r\ge1$, then every nonzero element of $M_r$ is at least $1$. Hence every nonunit of $K[M_r]$ has degree at least $1$, every factorization of a nonzero nonunit $f$ into nonunits has length at most $\deg f$, and $K[M_r]$ is a BFD for every field $K$. If $r=1/n$ with $n\ge2$, then every $0\neq s\in M_r$ satisfies $s=n\cdot (s/n)$ with $s/n\in M_r$, so $M_r$ has no atoms and is therefore not atomic. Writing $r=p/q$ with $\gcd(p,q)=1$, the remaining case $r\in((0,1)\cap\mathbb Q)\setminus\mathbb N^{-1}$ is exactly $1<p<q$. \medskip

Partial evidence for Conjecture~\ref{Conj:Gotti} has appeared in recent years. The first nontrivial case was settled by Bu \textit{et al.} \cite[Theorem~4.9]{bgz}, who proved that $\mathbb{Q}[M_{3/4}]$ satisfies the almost ACCP but not the ACCP, and hence is atomic. (For an integral domain $D$, the \emph{almost ACCP} means that for every nonempty subset $S\subseteq D\setminus\{0\}$ there are a common divisor $d$ of $S$ that is a product of irreducibles and some $s\in S$ such that $s/d$ satisfies the ACCP, that is, every ascending chain of principal ideals of $D$ starting at $(s/d)D$ stabilizes.) This gave the first known one-dimensional monoid algebra satisfying the almost ACCP but not the ACCP. More recently, Panpaliya \cite{Pan} established the atomicity of $\mathbb{Q}[M_r]$ for every $r=p/q\in\mathbb{Q}$ with $1<p<q$ and $q$ odd.
\medskip

For convenience, we recall some notation and concepts used throughout this paper. Let $M$ be a monoid, written multiplicatively. An element $b \in M$ is a \emph{unit} if $bc=1$ for some $c\in M$. We let $U(M)$ denote the group of units of $M$, and we say that $M$ is \emph{reduced} if $U(M)$ is trivial. A nonempty subset $N\subseteq M$ is a \emph{submonoid} of $M$ if it is closed under multiplication and contains the identity of $M$; for $S\subseteq M$, the submonoid $\langle S\rangle$ generated by $S$ is the intersection of all submonoids of $M$ containing $S$.

\smallskip

For $a,b\in M$, we say that $a$ \emph{divides} $b$, and write $a\mid_M b$ (or simply $a \mid b$), if $b=ac$ for some $c\in M$; we say that $a$ and $b$ are \emph{associates}, and write $a\sim b$, if $a\mid b$ and $b\mid a$. A submonoid $N$ of $M$ is \emph{divisor-closed} if every divisor in $M$ of an element of $N$ lies in $N$. An element $d\in M$ is a \emph{common divisor} of a nonempty subset $S\subseteq M$ if $d\mid s$ for all $s\in S$, and it is a \emph{maximal common divisor} (MCD) of $S$ if the only common divisors of $S/d:=\{s/d:s\in S\}$ are units of $M$. If every nonempty finite subset of $M$ has an MCD, then $M$ is called an \emph{MCD monoid}.

\smallskip

A nonunit $a\in M$ is an \emph{atom} (or \emph{irreducible}) if $a=bc$ with $b,c\in M$ implies that $b\in U(M)$ or $c\in U(M)$; the set of atoms of $M$ is denoted by $\mathcal{A}(M)$. An element of $M$ is \emph{atomic} if it is a unit or a finite product of atoms. Following Cohn \cite{C68}, $M$ is \emph{atomic} if every nonunit of $M$ is atomic. An atomic monoid $M$ is a \emph{bounded factorization monoid} (BFM) if for every nonunit $a\in M$ there is $n_0\in\mathbb{N}$ such that every factorization of $a$ into atoms has length at most $n_0$.\smallskip

Let $D$ be an integral domain and $D^*=D\setminus\{0\}$. We say that $D$ is \emph{atomic} (resp., a \emph{BFD}, an \emph{MCD domain}) if $D^*$ is an atomic monoid (resp., a BFM, an MCD monoid). A nonzero nonunit $x \in D$ has the \emph{bounded factorization property} (\emph{BF-property}) if there is $N(x)\in\mathbb{N}$ such that $x = x_1 \cdots x_n$ with each $x_i$ a nonunit of $D$ forces $n \le N(x)$. Every element with the BF-property is atomic, but the converse fails in general; see \cite[Example~2.1]{AAZ90}. Moreover, $D$ is a BFD if and only if every nonzero nonunit of $D$ has the BF-property \cite[Theorem~2.4]{AAZ90}.\smallskip

Now let $S$ be a commutative cancellative torsion-free monoid, written additively, and let $\prec$ be a total order on $S$. The \emph{monoid domain} of $S$ over $D$ is $D[S]=\{\sum_i a_iX^{s_i} \mid a_i\in D,\ s_i\in S\}$, which is an integral domain. Each nonzero $f\in D[S]$ has a unique representation $f= a_{1}X^{s_1}+a_{2}X^{s_2}+\cdots+a_{n}X^{s_n},$ where $n\in\mathbb{N}$, $0\neq a_{i}\in D$, and $s_1\prec s_2 \prec\cdots\prec s_n$ in $S$. The set $\supp(f)=\{s_1,\ldots,s_n\}$ is the \emph{support} of $f$, the element $\ord f:=s_1$ is its \emph{order}, the element $\deg f:=s_n$ is its \emph{degree}, $\lc(f):=a_n$ is its \emph{leading coefficient}, and $f(0)$ denotes its constant term. The units of $D[S]$ are the monomials $aX^s$ with $a\in U(D)$ and $s\in U(S)$ \cite[Corollary~4.2]{GP74}. Following \cite{GP74}, a nonzero $\phi\in D[S]$ is \emph{primitive} if only units of $D$ divide all the coefficients of $\phi$; equivalently, if the ideal $A_\phi$ of $D$ generated by the coefficients of $\phi$ is not contained in $dD$ for any nonunit $d\in D$. We say that $\phi$ is \emph{e-primitive} (\emph{exponent-primitive}) if no nonunit of $S$ divides all the exponents of $\phi$ in $S$.\smallskip

A \emph{Puiseux monoid} is an additive submonoid of $\mathbb{Q}_+$. Every rank-one torsion-free monoid that is not a group is isomorphic to a Puiseux monoid \cite[Theorem~3.12]{GGT21}. For a nonzero $x\in\mathbb{Q}$, write $x=n(x)/d(x)$ with $n(x)\in\mathbb{Z}$, $d(x)\in\mathbb{N}$, and $\gcd(n(x),d(x))=1$, and let $v_p\colon\mathbb{Q}^*\to\mathbb{Z}$ denote the $p$-adic valuation for a prime $p$. The monoid $M_r$ is reduced, torsion-free, and of rank one, so $U(M_r)=\{0\}$.
\medskip

Throughout this paper, let $r = p/q \in \mathbb{Q}$ with $\gcd(p,q) = 1$ and $1 < p < q$, and set
$M_r = \langle r^n : n \in \mathbb{Z}_+ \rangle$. Here, we prove that $K[M_r]$ is atomic for every $r=p/q\in\mathbb{Q}$ with $1<p<q$ and every finitely generated field $K$ of characteristic zero. This establishes Conjecture~\ref{Conj:Gotti} for a broad class of coefficient fields, rather than only for $K=\mathbb{Q}$. In fact, we obtain the stronger result that every e-primitive element of $K[M_r]$ satisfies the bounded factorization property. For certain special elements, this property persists even when $K$ is an arbitrary field of characteristic zero. We further show that $L[M_r]$ is atomic for every purely transcendental extension $L$ of a finitely generated field $K$ of characteristic zero, and that the MCD property ascends from $M_r$ to $L[M_r]$. Finally, in positive characteristic, when $q$ is prime and $K$ is a perfect field of characteristic $q$, we prove that every nonzero element of $K[X]$ is atomic in $K[M_r]$ and conclude that $K[M_r]$ is quasi-atomic.
\smallskip

As a brief overview of the paper, Section~\ref{sec:char0} treats the characteristic-zero case: we prove that $K[M_r]$ is atomic over finitely generated fields of characteristic zero (Corollary~\ref{Co2main}) and establish the bounded factorization property for e-primitive elements (Theorems~\ref{main:char0} and~\ref{main2}). We also prove that $L[M_r]$ is an atomic MCD domain for every purely transcendental extension $L$ of such a field (Proposition~\ref{prop:transc}). Section~\ref{sec:charq} addresses the positive-characteristic setting: when $q$ is prime and $K$ is perfect of characteristic $q$, every nonzero polynomial is atomic in $K[M_r]$ (Corollary~\ref{co:main}) and $K[M_r]$ is quasi-atomic (Corollary~\ref{coend}). Finally, Section~\ref{sec:open} is devoted to open questions: we give an example of e-primitive elements satisfying the BF-property in positive characteristic (Example~\ref{Ex:End}), and we ask whether every e-primitive element of $K[M_r]$ satisfies the BF-property, a positive answer to which would settle Conjecture~\ref{Conj:Gotti}.

%%%%%%%%%%%%%%%%%%%%%%%%%%%%%%%%%%%%%%%%%%%%%%%%%%%%%
\section{Atomicity in Characteristic Zero}\label{sec:char0}
In this section, $K$ denotes a field of characteristic zero, and $\overline K$ denotes an algebraic closure of $K$.

We establish the two main results of the paper here. The first main result shows that, for an arbitrary field $K$ of characteristic $0$, every e-primitive element of $K[M_r]$ whose associated polynomial has only $0$ and roots of unity as roots satisfies the bounded factorization property (Theorem~\ref{main:char0}). The second main result (Theorem~\ref{main2}) extends this by showing that if $K$ is a finitely generated field of characteristic $0$, then every e-primitive element of $K[M_r]$ satisfies the bounded factorization property. As a consequence, we obtain that $K[M_r]$ is atomic. \bigskip

Before proving these theorems, we recall elementary symmetric polynomials, Vieta's formulas, and Newton's identities. For a positive integer $n$, let
\begin{equation}\label{eq:elementary}
\esym{k}(\gamma_1,\dots,\gamma_n)
=\sum_{1\le i_1<\cdots<i_k\le n}\gamma_{i_1}\cdots\gamma_{i_k},
\qquad \esym{0}=1.
\end{equation}
If a monic polynomial $\Phi(X)=X^n+c_{n-1}X^{n-1}+\cdots+c_0$ has roots $\gamma_1,\dots,\gamma_n$ in an algebraic closure, then Vieta's formulas give $\,\,c_{n-\ell}=(-1)^\ell \esym{\ell}(\gamma_1,\dots,\gamma_n)\qquad (0\le \ell\le n).$\\
Newton's identities relate the power sums
$$S_\ell=\sum_{i=1}^n\gamma_i^\ell$$
to the elementary symmetric sums:
\begin{equation}\label{eq:newton}
S_\ell-\esym{1}S_{\ell-1}+\esym{2}S_{\ell-2}-\cdots
+(-1)^{\ell-1}\esym{\ell-1}S_1+(-1)^\ell\ell \esym{\ell}=0,
\qquad(1\le\ell\le n).
\end{equation}
When all $\gamma_i$ are nonzero, one also has
\begin{equation}\label{eq:inv}
\esym{k}(\gamma_1,\dots,\gamma_n) = \esym{n}(\gamma_1,\dots,\gamma_n)\, \esym{n-k}(\gamma_1^{-1},\dots,\gamma_n^{-1}).
\end{equation}

In what follows, we use the following elementary lemma, whose proof we include for completeness.

\begin{Lm}[{\cite[Lemma~2.1]{BCA26}}]\label{Lm:sym}
Let $a_1,\dots,a_n$ be roots of unity in $\overline K$ (not necessarily distinct). If $\esym{k}(a_1,\dots,a_n)=0$ for some $0\le k\le n$, then $\esym{n-k}(a_1,\dots,a_n)=0.$
\end{Lm}

\begin{proof}
Let $L=\mathbb Q(a_1,\dots,a_n)\subset\overline K$. Since each $a_i$ is a root of unity, it is algebraic over $\mathbb Q$. Hence $L$ is a number field, and therefore admits an embedding $\sigma:L\hookrightarrow\mathbb C$. Put $b_i=\sigma(a_i)$. Since the $b_i$ are roots of unity in $\mathbb C$, we have $b_i^{-1}=\overline{b_i}$. Using \eqref{eq:inv}, we get $\esym{k}(b_1,\dots,b_n) =\Bigl(\prod_{i=1}^n b_i\Bigr) \esym{n-k}(b_1^{-1},\dots,b_n^{-1})$. Since $\esym{k}(b_1,\dots,b_n)=0$, we obtain $\esym{n-k}(b_1^{-1},\dots,b_n^{-1})=0$. Complex conjugation gives $\esym{n-k}(b_1,\dots,b_n)=0$. Thus $\sigma\bigl(\esym{n-k}(a_1,\dots,a_n)\bigr)=0$. Since $\sigma$ is injective, we get $\esym{n-k}(a_1,\dots,a_n)=0$.
\end{proof}

\begin{Lm}\label{Lm:main}
Let $K$ be a field of characteristic $0$. Let $\Phi(X)$ be a monic nonconstant polynomial that divides $(X^n-1)^m$ in $K[X]$. If $k$ is the smallest positive integer such that the coefficient of $X^k$ in $\Phi(X)$ is nonzero, then $k\mid n$.
\end{Lm}

\begin{proof}
Set $d=\deg\Phi$, and let $\alpha_1,\dots,\alpha_d\in\overline K$ be its roots, counted with multiplicity. Since $\Phi(X)$ divides $(X^n-1)^m$ in $K[X],$ every $\alpha_i$ is an $n$-th root of unity, hence nonzero. Write $\Phi(X)=\sum_{j=0}^d a_jX^j$, where $a_d=1$, and let $k$ be the smallest positive integer with $a_k\ne0$. Thus $a_j=0$ for all $1 \le j < k$, and $ a_k\ne 0$. By Vieta's formulas,
$$\esym{d-j}(\alpha_1,\dots,\alpha_d)=0\qquad (1\le j<k),\quad\text{ and }\quad \esym{d-k}(\alpha_1,\dots,\alpha_d)\ne0.$$
Applying Lemma~\ref{Lm:sym} to the multiset $\{\alpha_1,\dots,\alpha_d\}$, we obtain $\esym{j}(\alpha_1,\dots,\alpha_d)=0$ for all $1 \le j < k$. Also, since $\esym{d-k}(\alpha_1,\dots,\alpha_d)\ne 0$, it follows from Lemma~\ref{Lm:sym} that $\esym{k}(\alpha_1,\dots,\alpha_d)\ne 0$.  Hence
\begin{equation}\label{eq:vanish}
\esym{1}=\cdots=\esym{k-1}=0, \qquad \esym{k}\ne0.
\end{equation}
Define the power sums
$$S_\ell=\sum_{i=1}^d\alpha_i^\ell\qquad(\ell\ge1).$$
Newton's identities \eqref{eq:newton} together with \eqref{eq:vanish} give inductively
\begin{equation}\label{eq:power}
S_1=\cdots=S_{k-1}=0,\qquad S_k\ne0.
\end{equation}
Indeed, for $\ell=k$, Newton's identity becomes $S_k+(-1)^k k \esym{k}=0$, so $S_k=(-1)^{k+1}k \esym{k}\ne0$. \medskip

Now, suppose for contradiction that $k\nmid n$. Let $\delta=\gcd(k,n)$, and set $u=k/ \delta$ and  $t=n/ \delta$. Thus  $\delta<k$ (as $\delta\mid k$ and $\delta\ne k$) and  $\gcd(u,t)=1$. For $i=1,\ldots,d$, define $\gamma_i=\alpha_i^\delta$. Then each $\gamma_i$ is a $t$-th root of unity, since $\gamma_i^t=\alpha_i^{\delta t}=\alpha_i^n=1.$ Because $\delta<k$, \eqref{eq:power} gives
\begin{equation}\label{eq:gamma}
\sum_{i=1}^d\gamma_i=\sum_{i=1}^d\alpha_i^\delta=S_\delta=0.
\end{equation}
Choose a primitive $t$-th root of unity $\zeta$ in $\overline K$, and write $\gamma_i=\zeta^{b_i}$ with integers $b_i$. Then \eqref{eq:gamma} becomes
$$\sum_{i=1}^d\zeta^{b_i}=0.$$
Since $\gcd(u,t)=1$, the map $\zeta\mapsto\zeta^u$ extends to a field automorphism $\sigma$ of $\mathbb Q(\zeta)$ \cite[Theorem~2.5]{LW}. Applying $\sigma$ to the last equality yields
$$0=\sum_{i=1}^d\sigma(\zeta^{b_i})=\sum_{i=1}^d\zeta^{ub_i}=\sum_{i=1}^d\gamma_i^u=\sum_{i=1}^d\alpha_i^{\delta u}=\sum_{i=1}^d\alpha_i^k=S_k,$$
contradicting $S_k\ne0$ from \eqref{eq:power}. Therefore $k\mid n$.
\end{proof}

\begin{rk}\label{rk:charl}
Lemma~\ref{Lm:main} fails in positive characteristic $\ell$. For example, in $\F_2[X]$ we have $X^7-1=(X^4+X^3+X^2+1)(X^3+X^2+1)$, and for the monic factor $\Phi=X^4+X^3+X^2+1$ one has $k=2$, which does not divide $7$. More generally, $\Phi=(X^n-1)^\ell=X^{n\ell}-1$ divides $(X^n-1)^\ell$, but $k=n\ell\nmid n$. In the proof, the step $S_k=(-1)^{k+1}k\,\esym{k}\neq0$ requires $\ell\nmid k$. This is why Section~\ref{sec:charq} uses a different method.
\end{rk}

\begin{Lm}\label{Lemma:small-factor}
Let $f\in K[M_r]$ be nonzero, and let $f=\prod_{i=1}^t f_i$ be a factorization of $f$ into nonunits $f_i\in K[M_r]$. For every integer $m\ge 0$, if $t\ge \left\lfloor \frac{\deg f}{r^m}\right\rfloor+1$, then at least one factor $f_i$ satisfies $\deg f_i<r^m$.
\end{Lm}

\begin{proof}
Suppose that $\deg f_i\ge r^m$ for every $i=1,\ldots,t$. Then, since $\deg f=\sum_{i=1}^t\deg f_i$, we get $\deg f\ge t\,r^m$. On the other hand, the hypothesis on $t$ gives
$$t\ge \left\lfloor \frac{\deg f}{r^m}\right\rfloor+1>\frac{\deg f}{r^m},$$
so $t\,r^m>\deg f$, a contradiction.
\end{proof}

Note that for every $0\neq f\in K[M_r]$ there exists a smallest nonnegative integer $e$ such that $f(X^{q^{e}})\in K[X]$. The polynomial $P_f(X):=f(X^{q^{e}})$ is called the polynomial associated with $f$. Let $\mathcal{R}_K:=\{0\}\cup\{\zeta\in\overline{K}:\ \zeta^n=1 \text{ for some } n\in\mathbb{N}\}$ be the set consisting of zero and the roots of unity in $\overline{K}$. We say that $f$ is \emph{$\mathcal{R}_K$-rooted} if every root of $P_f$ in $\overline{K}$ lies in $\mathcal{R}_K$.

The substitution $X\mapsto X^{c}$ ($c\in\mathbb N$) replaces each root of a polynomial by its $c$-th roots, and $\xi\in\mathcal R_K$ if and only if $\xi^c\in\mathcal R_K$. Hence this condition does not change if $P_f$ is replaced by $f(X^{q^{e'}})$ for any $e'\ge e$. Moreover, since $\operatorname{char}K=0$, the polynomial $X^a-1$ ($a\in\mathbb N$) is separable. Therefore $f$ is $\mathcal R_K$-rooted if and only if $P_f\mid_{K[X]}(X^a-1)^bX^c$ for some $a\in\mathbb N$ and $b,c\in\mathbb Z_+$. For $a$ take the least common multiple of the orders of the nonzero roots of $P_f$ (or $a=1$ if there are none), for $b$ the largest multiplicity of a nonzero root, and for $c$ the multiplicity of the root $0$. Finally, if $f=X^m\phi$ where $m\in M_r$ and $\phi\in K[M_r]$, then computing $P_f$ and $P_\phi$ with a common exponent $e'$ gives $f(X^{q^{e'}})=X^{mq^{e'}}\phi(X^{q^{e'}})$. Hence $f$ is $\mathcal{R}_K$-rooted if and only if $\phi$ is.

The following lemma contains the core of the argument.

\begin{Lm}\label{Lm:key}
Let $p_0$ be a prime divisor of $p$. Let $\phi\in K[M_r]$ with $|\supp\phi|\ge2$, and let $e,j\in\mathbb Z_+$, $a\in\mathbb N$ and $b,c\in\mathbb Z_+$ be such that $\phi(X^{q^e})\in K[X]$ and
$$\phi(X^{q^{e}})\big|_{K[X]}(X^{aq^{j}}-1)^bX^{c}.$$
Then $\deg\phi\ge r^{v_{p_0}(a)}$.
\end{Lm}

\begin{proof}
Set $m:=v_{p_0}(a)$, $s_0:=\ord\phi$, $s_1:=\min(\supp\phi\setminus\{s_0\})$, and $\Phi(X):=X^{-s_0q^{e}}\phi(X^{q^{e}})$. Since $\phi(X^{q^e})\in K[X]$,  $\Phi\in K[X]$. Moreover $\Phi(0)\ne0$, and $\Phi$ is nonconstant because $|\supp\phi|\ge2$. As $\Phi$ is coprime to $X$, we get $\Phi\mid_{K[X]}(X^{aq^{j}}-1)^b$; in particular $b\ge1$. The monic polynomial $\Phi/\lc(\Phi)$ also divides $(X^{aq^j}-1)^b$, and the smallest positive exponent occurring in it is $k:=q^{e}(s_1-s_0)$. By Lemma~\ref{Lm:main}, $k\mid aq^{j}$. Since $p_0\mid p$ and $\gcd(p,q)=1$, we have $p_0\nmid q$, hence
$$v_{p_0}(s_1-s_0)=v_{p_0}(k)\le v_{p_0}(aq^j)=m.$$
Suppose, for a contradiction, that $\deg\phi<r^m$. Then $0\le s_0<s_1\le\deg\phi<r^m$. Since $\mathcal A(M_r)=\{r^n:n\in\mathbb Z_+\}$, we can write $s_i=\sum_n c_{i,n}r^n$ with $c_{i,n}\in\mathbb Z_+$, $i=0,1$. If $c_{i,n}>0$, then $r^n\le s_i<r^m$, hence $n\ge m+1$ because $0<r<1$. Thus
$$s_1-s_0=\sum_{n\ge m+1}(c_{1,n}-c_{0,n})\,r^n .$$
Every nonzero term has $p_0$-adic valuation at least $v_{p_0}(r^n)=n\,v_{p_0}(p)\ge n\ge m+1$, so $v_{p_0}(s_1-s_0)\ge m+1$, a contradiction. Therefore $\deg\phi\ge r^m$.
\end{proof}

Our first main result is the following.

\begin{Th}\label{main:char0}
Let $f$ be a nonzero nonunit e-primitive element of $K[M_r]$. If $f$ is $\mathcal{R}_K$-rooted, then $f$ satisfies the BF-property in $K[M_r]$. More precisely, if $P_f\mid_{K[X]}(X^a-1)^bX^c$ with $a\in\mathbb N$ and $b,c\in\mathbb Z_+$, and $p_0$ is a prime divisor of $p$, then every factorization of $f$ into nonunits of $K[M_r]$ has length at most $\left\lfloor (\deg f)/r^{v_{p_0}(a)}\right\rfloor$.
\end{Th}

\begin{proof}
Let $e_0$ be the integer with $P_f(X)=f(X^{q^{e_0}})$, and let $a,b,c$ be as in the statement; they exist because $f$ is $\mathcal R_K$-rooted. Put $m:=v_{p_0}(a)$ and $N:=\left\lfloor (\deg f)/r^m\right\rfloor$. Suppose, for a contradiction, that $f=\prod_{i=1}^{t}f_i$ with each $f_i$ a nonunit and $t\ge N+1$. By Lemma~\ref{Lemma:small-factor}, some factor $\phi:=f_i$ satisfies $\deg\phi<r^m$. Since $f$ is e-primitive, $\phi$ is not a monomial, so $|\supp\phi|\ge2$. Put $\psi:=f/\phi\in K[M_r]$, and choose $e\ge e_0$ such that $\phi(X^{q^{e}})$ and $\psi(X^{q^{e}})$ lie in $K[X]$. Then $\phi(X^{q^{e}})\mid f(X^{q^{e}})$ in $K[X]$. On the other hand, $P_f\bigl(X^{q^{e-e_0}}\bigr)\ \big|\ (X^{aq^{e-e_0}}-1)^bX^{cq^{e-e_0}}$ in $K[X]$ because $P_f\mid(X^a-1)^bX^c$. As $f(X^{q^{e}})=P_f\bigl(X^{q^{e-e_0}}\bigr)$, it follows that   
\begin{equation}\label{cyclotomic}
\phi(X^{q^{e}})\ \ \big|_{K[X]}\ (X^{aq^{e-e_0}}-1)^bX^{cq^{e-e_0}}. 
\end{equation}
 Thus Lemma~\ref{Lm:key} gives $\deg\phi\ge r^m$, a contradiction. Hence every factorization of $f$ into nonunits has length at most $N$.
\end{proof}

\begin{Co}\label{Co1}
Let $f\in K[M_r]$ be a nonzero nonunit. If $f$ is $\mathcal{R}_K$-rooted, then $f$ is atomic in $K[M_r]$.
\end{Co}

\begin{proof} 
Since $M_r$ is atomic, we may suppose that $f$ is not a monomial. By \cite[Example 4.3]{GP23}, $M_r$ is an MCD-monoid. Thus, there exist $m \in M_r$ and an e-primitive $\phi\in K[M_r]$ such that $f = X^m \phi$; moreover, $\phi$ is not a monomial, hence it is a nonunit.  As noted above, $\phi$ is $\mathcal{R}_K$-rooted, so $\phi$ has the BF-property by Theorem~\ref{main:char0}, and in particular is atomic.  On the other hand, since $M_r$ is atomic, $X^m$ is atomic in $K[M_r]$. Consequently, $f$ is atomic in $K[M_r]$.
\end{proof}

\begin{rk}
The bound in Theorem~\ref{main:char0} is attained by $f=X-1\in K[M_r]$. Here $P_f=X-1$ and $a=1$, so the bound is $\lfloor 1/r^0\rfloor=1$. Indeed, $f$ is irreducible in $K[M_r]$ since $\deg f=1$ and $1$ is an atom of $M_r$. Thus the bound in Theorem~\ref{main:char0} is sharp.
\end{rk}

The case of a finitely generated field rests on the following factorization lemma.

\begin{Lm}[{\cite[Theorem~3.11]{BE22}}]\label{thm:BE}
Let $K$ be a finitely generated field of characteristic $0$, and let $G\in K[X]$ be a nonconstant polynomial with no root in $\mathcal R_K$. Then for every $n\in\mathbb N$, the element $G(X^{1/n})$ of $K[\mathbb Q_+]$ is a finite product of prime elements of $K[\mathbb Q_+]$.
\end{Lm}

\begin{rk}\label{rk:fg}
The finite generation of $K$ cannot be dropped in Lemma~\ref{thm:BE}. Over $\overline{\mathbb Q}$, for every $n\in\mathbb N$ we have
$$X-2=\prod_{\zeta^n=1}\bigl(X^{1/n}-\zeta\,2^{1/n}\bigr)\quad\text{in }\overline{\mathbb Q}[\mathbb Q_+],$$
so $X-2$ has divisors of arbitrarily small positive degree. Hence it is not a finite product of primes, since such a product has only finitely many divisors up to associates. In the proof of Theorem~\ref{main2}, the condition that $K$ is finitely generated is used only in Lemma~\ref{thm:BE}.
\end{rk}

Our second main result is the following.

\begin{Th}\label{main2}
Let $f$ be a nonzero nonunit e-primitive element of $K[M_r]$. If $K$ is finitely generated, then $f$ satisfies the BF-property in $K[M_r]$.
\end{Th}

\begin{proof}
Let $e_0$ be the smallest nonnegative integer with $P_f(X)=f(X^{q^{e_0}})\in K[X]$. Factor
$$P_f(X)=uG(X)\Psi(X),$$
where $u\in K$ and $G,\Psi\in K[X]$ are monic, every root of $\Psi$ lies in $\mathcal{R}_K$, and $G$ has no root in $\mathcal{R}_K$. If $G=1$, then $f$ is $\mathcal R_K$-rooted and the result follows from Theorem~\ref{main:char0}. Assume $G\ne1$, and choose $a\in\mathbb N$ and $b,c\in\mathbb Z_+$ with $\Psi\mid_{K[X]}(X^a-1)^bX^c$. By Lemma~\ref{thm:BE}, $g(X):=G(X^{1/q^{e_0}})$ has a factorization $g=\prod_{i=1}^{k}g_i^{k_i}$ into prime elements $g_i$ of $K[\mathbb{Q}_+]$. Each $g_i$ is a nonunit, hence nonconstant, so $\deg g_i>0$. Since $0<r<1$, there is a smallest nonnegative integer $d$ such that $r^{d}<\min\{\deg g_i: i=1,\ldots,k\}$. Let $p_0$ be a prime divisor of $p$, and put
$$m:=\max\{v_{p_0}(a),d\}\qquad\text{and}\qquad N:=\left\lfloor\frac{\deg f}{r^m}\right\rfloor.$$
Note that $m$ and $N$ depend only on $f$. We show that every factorization of $f$ into nonunits has length at most $N$. Suppose, for a contradiction, that $f=\prod_{j=1}^{t}f_j$ with $t\ge N+1$ and each $f_j$ a nonunit. By Lemma~\ref{Lemma:small-factor}, some factor $\phi:=f_j$ satisfies $\deg\phi<r^m$, and $|\supp\phi|\ge2$ because $\phi$ is a nonunit divisor of the e-primitive element $f$. Hence, for every $i=1,\ldots,k$,
$$\deg\phi<r^m\le r^{d}<\deg g_i.$$
 Since $g_i$ is prime and $\deg g_i>\deg\phi$, we have $g_i\nmid\phi$. Thus, in $K[\Q_+]$, we have $\gcd(\phi,g_i)=1$ for all $i$, and hence $\gcd(\phi,g)=1$. Consider $e\ge e_0$ such that $\phi(X^{q^{e}})$ lies in $K[X]$ and divides $f(X^{q^{e}})$ in $K[X]$. Since $\gcd(\phi, g)=1$ in $K[\mathbb{Q}_+]$ and $g(X^{q^{e}})=G(X^{q^{e-e_0}})$, it follows that $\gcd(\phi(X^{q^{e}}), G(X^{q^{e-e_0}}))=1$  in $K[X]$. Since $f(X^{q^{e}})=uG(X^{q^{e-e_0}}) \Psi (X^{q^{e-e_0}})$, it follows that $\phi(X^{q^{e}})\mid\Psi(X^{q^{e-e_0}})$ in $K[X]$. Therefore  $$\phi(X^{q^{e}}) \big|_{K[X]} (X^{aq^{e-e_0}}-1)^b X^{cq^{e-e_0}}.$$ 
By Lemma~\ref{Lm:key}, $\deg\phi\ge r^{v_{p_0}(a)}\ge r^m$, a contradiction.
\end{proof}
We therefore obtain the following corollary.

\begin{Co}\label{Co2main}
If $K$ is finitely generated, then the Puiseux algebra $K[M_r]$ is atomic.
\end{Co}

\begin{proof}
By Theorem~\ref{main2} and an argument similar to that in the proof of Corollary~\ref{Co1}, every nonzero nonunit element of $K[M_r]$ is atomic. Hence $K[M_r]$ is atomic.
\end{proof}

\begin{rk}%\label{rk:notBFD}
\begin{enumerate}
\item[]
\item The field $\mathbb{Q}$ is finitely generated (it is the prime field of characteristic $0$), so Corollary~\ref{Co2main} applies with $K=\mathbb{Q}$: the algebra $\mathbb{Q}[M_r]$ is atomic for every $r=p/q$ with $1<p<q$. This recovers the case $r=3/4$ of Bu \textit{et al.} \cite[Theorem~4.9]{bgz}, and it removes the assumption that $q$ is odd from the result of Panpaliya \cite{Pan}. 
\item The restriction to e-primitive elements in Theorems~\ref{main:char0} and~\ref{main2} cannot be removed: $K[M_r]$ is not a BFD for any field $K$. Indeed, $M_r$ does not satisfy the ACCP, so it is not a BFM. Hence some $s\in M_r$ has factorizations into atoms of $M_r$ of unbounded lengths, and then $X^s$ has factorizations into atoms of $K[M_r]$ of unbounded lengths. Thus ``stronger'' in the abstract means stronger than atomicity. We do not know whether $K[M_r]$ is atomic when $K$ is not finitely generated. For non-finitely generated $K$, the next result provides a partial answer in the case of purely transcendental extensions.
\end{enumerate}

\end{rk}

We end this section with a result showing that Corollary~\ref{Co2main} can hold even when $K$ is not finitely generated: for every purely transcendental extension $L$ of a finitely generated field $K$ of characteristic $0$, the algebra $L[M_r]$ is atomic. It also shows that the MCD property ascends from $M_r$ to $L[M_r]$. We need three lemmas; for more general descent results of the kind in Lemma~\ref{lem:descent}, see \cite{AAZ92}.

\begin{Lm}\label{lem:descent}
Let $R$ be a UFD with quotient field $F$. If $F[M_r]$ is atomic, then $R[M_r]$ is atomic.\end{Lm}

\begin{proof}
The units of $R[M_r]$ are the units of $R$, since $M_r$ is reduced \cite[Corollary~4.2]{GP74}. For a prime element $x$ of $R$, we have $R[M_r]/x R[M_r]\cong(R/x R)[M_r]$, which is a domain; so $x$ is prime in $R[M_r]$. For $0\ne H\in R[M_r]$, let $c(H)\in R$ be a gcd of its coefficients. Then $H$ is primitive if and only if $c(H)\in U(R)$, and $c(aH)\sim a\,c(H)$ for $0\ne a\in R$. If $H_1,H_2$ are primitive, so is $H_1H_2$: otherwise a prime $x$ of $R$ divides all coefficients of $H_1H_2$, and since $x$ is prime in $R[M_r]$ it divides $H_1$ or $H_2$. Every nonzero element of $F[M_r]$ has the form $\lambda H$ with $\lambda\in F^*$ and $H\in R[M_r]$ primitive.

Now let $f\in R[M_r]$ be a nonzero nonunit and write $f=c(f)f_0$ with $f_0$ primitive. The element $c(f)$ is a unit or a product of primes of $R$, which are primes, hence atoms, of $R[M_r]$. We may therefore assume that $f_0$ is a nonunit. Then $f_0\notin R$ (a primitive element of $R$ is a unit), so $f_0$ is a nonunit of $F[M_r]$. Write $f_0=h_1\cdots h_t$ with atoms $h_j$ of $F[M_r]$, and $h_j=\lambda_jH_j$ with $\lambda_j\in F^*$ and $H_j\in R[M_r]$ primitive. Then $f_0=\lambda H_1\cdots H_t$ with $\lambda=\prod_j\lambda_j=\alpha/\beta$, where $\alpha,\beta\in R$ are coprime. From $\beta f_0=\alpha H_1\cdots H_t$ and the primitivity of $f_0$ and of $H_1\cdots H_t$ we get $\beta\sim\alpha$, so $\lambda\in U(R)$. Finally, we claim that each $H_j$ is an atom of $R[M_r]$. Indeed, it is a nonunit since it is nonconstant. If $H_j = G_1 G_2$ in $R[M_r]$, then, since $H_j$ is an associate of the atom $h_j$ in $F[M_r]$, one of $G_1, G_2$ is a unit of $F[M_r]$, say $G_1 \in F^* \cap R[M_r] = R^*$. Then $G_1$ divides all coefficients of the primitive element $H_j$, so $G_1 \in U(R)$. Hence $f = c(f)\lambda H_1\cdots H_t$ is atomic.
\end{proof}
\begin{Lm}\label{lem:transc-atoms}
Let $F$ be an infinite field, and let $\mathcal Z$ be a set of indeterminates over $F$. Every atom of $F[M_r]$ is an atom of $F(\mathcal Z)[M_r]$.
\end{Lm}

\begin{proof}
Let $g$ be an atom of $F[M_r]$, hence a nonunit of $F(\mathcal Z)[M_r]$. Suppose $g=g_1g_2$ in $F(\mathcal Z)[M_r]$. Only finitely many indeterminates $Z_1,\dots,Z_n$ occur in $g_1,g_2$. Choose nonzero $c_1,c_2\in F[Z_1,\dots,Z_n]$ with $G_i:=c_ig_i\in F[Z_1,\dots,Z_n][M_r]$, so that $c_1c_2\,g=G_1G_2$. Since $F$ is infinite, there is $z=(z_1,\ldots,z_n)\in F^n$ at which $c_1c_2$ and the coefficients of $X^{\ord G_i}$ and $X^{\deg G_i}$ in $G_i$ ($i=1,2$) do not vanish. Evaluation at $z$ gives $c_1(z)c_2(z)\,g=G_1(z)G_2(z)$ in $F[M_r]$, with $\ord G_i(z)=\ord G_i$ and $\deg G_i(z)=\deg G_i$. As $g$ is an atom and $c_1(z)c_2(z)\in F^*$, one of $G_1(z),G_2(z)$, say $G_1(z)$, is a nonzero constant. Then $\ord G_1=\deg G_1=0$, so $G_1\in F[Z_1,\dots,Z_n]$ and $g_1=G_1/c_1\in F(\mathcal Z)^*$ is a unit.
\end{proof}

\begin{Lm}[{\cite[Theorem~1.4]{AAZ90}}]\label{lem:MCD}
Let $R$ be an integral domain, and let $Y_1,Y_2$ be indeterminates over $R$. If $R[Y_1,Y_2]$ is atomic, then $R$ is an MCD domain.
\end{Lm}

\begin{Pro}\label{prop:transc}
Let $L=K(\{Y_i\}_{i\in I})$, where $\{Y_i\}_{i\in I}$ is a (possibly empty) family of indeterminates over $K$, and assume that $K$ is finitely generated. Then $L[M_r]$ is an atomic MCD domain. In particular, $K[M_r]$ is an atomic MCD domain.
\end{Pro}

\begin{proof}
 Let $f\in L[M_r]$ be a nonzero nonunit. Its coefficients lie in $L_J:=K(\{Y_j\}_{j\in J})$ for some finite $J\subseteq I$. The field $L_J$ is finitely generated over $\mathbb Q$, so $L_J[M_r]$ is atomic by Corollary~\ref{Co2main}. Moreover, $f$ is a nonunit of $L_J[M_r]$, because it is nonconstant. Write $f=h_1\cdots h_t$ with atoms $h_j$ of $L_J[M_r]$. Since $L=L_J(\{Y_i\}_{i\in I\setminus J})$ and $L_J$ is infinite, Lemma~\ref{lem:transc-atoms} shows that each $h_j$ is an atom of $L[M_r]$. Hence $L[M_r]$ is atomic.

We now turn to the proof that $L[M_r]$ is an MCD domain. Let $Z_1,Z_2$ be indeterminates over $L$. The field $L(Z_1,Z_2)$ is again a purely transcendental extension of $K$, so $L(Z_1,Z_2)[M_r]$ is atomic by the first part. Since $R:=L[Z_1,Z_2]$ is a UFD with quotient field $L(Z_1,Z_2)$, Lemma~\ref{lem:descent} shows that $R[M_r]\cong(L[M_r])[Z_1,Z_2]$ is atomic. By Lemma~\ref{lem:MCD}, $L[M_r]$ is an MCD domain. The last assertion is the case $I=\emptyset$.
\end{proof}

\section{Positive Characteristic Case}\label{sec:charq}

Throughout this section, $q$ is a prime and $K$ is a perfect field of characteristic $q$, for instance a finite field or an algebraically closed field of characteristic $q$. 

For $S\subseteq\mathbb{Q}_+$ and $c\in\mathbb{N}$ we write $cS:=\{cs:s\in S\}$. Recall that in characteristic $q$ the Frobenius map is additive, so for $h=\sum c_tX^t\in K[M_r]$ and $e\in\mathbb{Z}_+$,
\begin{equation}\label{eq:frob}
h^{q^e}=\sum c_t^{q^e}X^{q^et},\qquad\text{hence}\qquad \supp(h^{q^e})=q^e\supp(h).
\end{equation}
Since $K[M_r]$ is a domain, $a^{q^e}=b^{q^e}$ implies $(a-b)^{q^e}=0$, hence $a=b$; that is, $a\mapsto a^{q^e}$ is injective on $K[M_r]$.

The main goal of this section is to prove that every nonzero $f\in K[X]$ is atomic in $K[M_r]$; this is Corollary~\ref{co:main} below. The proof relies on Theorem~\ref{thm:main}, which shows that if $f\in K[X]$ is irreducible and $g\in K[M_r]$ is chosen with $k\ge0$ maximal such that $f=g^{q^k}$, then $g$ remains irreducible in $K[M_r]$. The preparatory results are of two kinds. Lemmas~\ref{lem:clear}, \ref{lem:coef} and~\ref{Lm2} control $q$-th powers in $K[M_r]$. Lemmas~\ref{lem:lead}, \ref{lem:val} and~\ref{lem:bdk} show that the exponent $k$ is bounded, which is Corollary~\ref{cor:kmax}.\medskip

We begin with the fact that Frobenius powers clear denominators.

\begin{Lm}\label{lem:clear}
For every $h\in K[M_r]$ there exists $N\in\Z_+$ such that $h^{q^N}\in K[X]$.
\end{Lm}

\begin{proof}
Every element of $M_r$ has the form $t=\sum_{j=0}^{d}n_jp^j/q^j$ with $n_j\in\Z_+$, so $q^dt\in\mathbb{Z}_+$. Since $\supp(h)$ is finite, there is $N$ such that $q^Nt\in\mathbb{Z}_+$ for all $t\in\supp(h)$. By \eqref{eq:frob}, $h^{q^N}\in K[X]$.
\end{proof}

The next lemma is the core computation behind the rigidity statement.

\begin{Lm}\label{lem:coef}
Let $g\in K[M_r]$ with $g(0)\neq0$, and suppose $g$ is not a $q$-th power in $K[M_r]$. If $g^n=h^{q^e}$ for some $h\in K[M_r]$ and $n,e\in\mathbb{N}$, then $q\mid n$.
\end{Lm}

\begin{proof}
Let $S:=\supp(g)$ and write $g=\sum_{s\in S}c_sX^s$. If $S\subseteq qM_r$, say $s=qs'$ with $s'\in M_r$ for each $s\in S$, then, since $K$ is perfect,
$$g=\sum_{s\in S}c_sX^{qs'}=\Bigl(\sum_{s\in S}c_s^{1/q}X^{s'}\Bigr)^q$$
is a $q$-th power in $K[M_r]$, contrary to the hypothesis. Hence $S\not\subseteq qM_r$, and we may choose $s\in S\setminus qM_r$ minimal. Since $g(0)\ne0$, we have $0\in S\cap qM_r$, so $s>0$ and $c_0\neq0$.

Consider the coefficient of $X^s$ in $g^n$, which is the sum of $c_{t_1}\cdots c_{t_n}$ over all $(t_1,\dots,t_n)\in S^n$ with $t_1+\cdots+t_n=s$. If all $t_i\in qM_r$, then $s\in qM_r$, since $qM_r$ is closed under addition; this is a contradiction. So some $t_{i_0}\notin qM_r$. Then $t_{i_0}\ge s$ by minimality, while $t_{i_0}\le s$ because all $t_i\ge0$. Thus $t_{i_0}=s$ and $t_i=0$ for $i\ne i_0$. Hence the coefficient of $X^s$ in $g^n$ is $n\,c_sc_0^{\,n-1}$.

Suppose $q\nmid n$. Then this coefficient is nonzero in $K$, so $s\in\supp(g^n)$. But $g^n=h^{q^e}$, and $e\ge1$, so by \eqref{eq:frob}
$$s\in\supp(h^{q^e})=q^e\supp(h)\subseteq q^eM_r\subseteq qM_r,$$
a contradiction. Therefore $q\mid n$.
\end{proof}

The next lemma is the rigidity statement at the heart of the argument.

\begin{Lm}\label{Lm2}
Let $g\in K[M_r]$ with $g(0)\neq0$, and suppose $g$ is not a $q$-th power in $K[M_r]$. If $g^m=h^{q^N}$ with $h\in K[M_r]$ and $m,N\in\mathbb{N}$, then $q^N\mid m$.
\end{Lm}

\begin{proof}
Write $m=\mu q^v$ with $\mu\in\mathbb{N}$, $v\in\mathbb{Z}_+$ and $q\nmid\mu$. Suppose, for a contradiction, that $N>v$. Then
$$(g^{\mu})^{q^v}=g^m=h^{q^N}=\bigl(h^{q^{N-v}}\bigr)^{q^v},$$
and injectivity of $a\mapsto a^{q^v}$ on $K[M_r]$ gives $g^\mu=h^{q^{N-v}}$ with $N-v\ge1$. By Lemma~\ref{lem:coef}, $q\mid\mu$, contradicting $q\nmid\mu$. Hence $N\le v$, so $q^N\mid q^v\mid m$.
\end{proof}

We now turn to the finiteness of the maximal exponent $k$ in Theorem~\ref{thm:main}. We first control the leading coefficient of a shortest representation of an element of $M_r$.

\begin{Lm}\label{lem:lead}
Let $s\in M_r\setminus\Z_+$, and let $s=\sum_{j=0}^dn_jr^j$ with $n_j\in\Z_+$, $n_d\ge1$, be a representation of minimal degree $d$. Then $d\ge1$ and $q\nmid n_d$.
\end{Lm}

\begin{proof}
If $d=0$, then $s=n_0\in\Z_+$, which is excluded; so $d\ge1$. If $q\mid n_d$, say $n_d=qn_d'$, then $n_dr^d=n_d'p\,r^{d-1}$ because $qr=p$. Replacing $n_dr^d$ by $n_d'p\,r^{d-1}$ gives a representation of $s$ of degree at most $d-1$, contradicting the minimality of $d$.
\end{proof}

\begin{Lm}\label{lem:val}
If $s\in M_r$ and $v_q(s)<0$, then $s\ge r^{-v_q(s)}$.
\end{Lm}

\begin{proof}
Since $v_q(s)<0$, $s\notin\mathbb{Z}_+$. Take a representation $s=\sum_{j=0}^dn_jr^j$ of minimal degree $d$ with $n_d\ge1$. By Lemma~\ref{lem:lead}, $d\ge1$ and $q\nmid n_d$. Now
$$q^ds=\sum_{j=0}^dn_jp^jq^{d-j}\in\mathbb{Z}_+,\qquad q^ds\equiv n_dp^d\pmod q,$$
and $q\nmid n_dp^d$ because $q$ is prime, $q\nmid n_d$ and $\gcd(p,q)=1$. So $v_q(q^ds)=0$, that is, $d=-v_q(s)$. Finally, all summands of $s$ are nonnegative and $n_d\ge1$, so $s\ge r^d=r^{-v_q(s)}$.
\end{proof}

\begin{Lm}\label{lem:bdk}
For every $e\in\mathbb{N}$, the set $\Lambda_e:=\{k\in\mathbb{Z}_+:\ e/q^k\in M_r\}$ is bounded above by
$$\left\lfloor v_q(e)+\log_p\!\left(\frac{e}{q^{v_q(e)}}\right)\right\rfloor.$$
\end{Lm}

\begin{proof}
Put $v:=v_q(e)$ and let $k\in\Lambda_e$. Since $e/q^v\ge1$, the logarithm is nonnegative, so if $k\le v$ there is nothing to prove. Suppose $k>v$ and put $s:=e/q^k\in M_r$. Then $v_q(s)=v-k<0$, so Lemma~\ref{lem:val} gives
$$\frac{e}{q^k}\ \ge\ \Bigl(\frac pq\Bigr)^{k-v}.$$
Multiplying by $q^k$ yields $e/q^v\ge p^{k-v}$, that is, $k-v\le\log_p(e/q^v)$. Hence $k\le v+\log_p(e/q^v)$, and since $k$ is an integer, $k\le\lfloor v+\log_p(e/q^v)\rfloor$.
\end{proof}

\begin{Co}\label{cor:kmax}
If $f\in K[X]\setminus K$, there is a maximal $k\in\mathbb{Z}_+$ such that $f=g^{q^k}$ for some $g\in K[M_r]$.
\end{Co}

\begin{proof}
The set of such $k$ contains $0$ (take $g=f$). Choose a positive exponent $e$ of $f$. If $f=g^{q^k}$, then by \eqref{eq:frob} $e=q^ks$ for some $s\in\supp(g)\subseteq M_r$, so $k\in\Lambda_e$. By Lemma~\ref{lem:bdk}, $\Lambda_e$ is bounded above, so the set of such $k$ is a nonempty bounded subset of $\mathbb{Z}_+$ and has a maximum.
\end{proof}

For this maximal $k$, the element $g$ with $f=g^{q^k}$ is unique, because $a\mapsto a^{q^k}$ is injective on $K[M_r]$. We now have the tools needed to prove the main theorem of this section.

\begin{Th}\label{thm:main}
Let $f\in K[X]$ be irreducible in $K[X]$, and let $k\in\mathbb{Z}_+$ be maximal such that $f=g^{q^k}$ for some $g\in K[M_r]$. Then $g$ is irreducible in $K[M_r]$. In particular, $f$ is atomic in $K[M_r]$.
\end{Th}

\begin{proof}
Since $K$ is perfect, scaling $f$ by any nonzero element $c \in K$ preserves our hypotheses, since $cf = (c^{1/q^k}g)^{q^k}$ and $k$ remains maximal. Hence, we may assume that $f$ is monic, and consequently so is $g$. Recall that $f$ is nonconstant, so $g$ is nonconstant. Since the units of $K[M_r]$ are the nonzero constants, $g$ is a nonzero nonunit. We distinguish two cases.\smallskip

\noindent\emph{Case 1: $f=X$.} Since  $f=g^{q^k}$ and $f$ is a monomial, it follows from \cite[Lemma~4.1]{GP74} that $g=aX^s$ for some $0\neq a\in K$ and $s\in M_r$.  Hence  $s=1/q^k\in M_r$, that is, $k\in\Lambda_1$. By Lemma~\ref{lem:bdk}, $\Lambda_1\subseteq[0,\lfloor\log_p 1\rfloor]=\{0\}$, so $k=0$ and $g=f=X$. Since $1$ is an atom of $M_r$, $X$ is irreducible in $K[M_r]$.\smallskip

\noindent\emph{Case 2: $f(0)\ne0$.} Since $g(0)^{q^k}=f(0)\neq0$, we have $g(0)\ne0$. By the maximality of $k$, $g$ is not a $q$-th power in $K[M_r]$ (otherwise $f$ would be a $q^{k+1}$-th power). Suppose $g=g_1g_2$ with $g_1,g_2\in K[M_r]$. Replacing $g_1,g_2$ by the associates $g_1/\lc(g_1)$ and $\operatorname{lc}(g_1)\,g_2$, we may assume $\operatorname{lc}(g_1)=\operatorname{lc}(g_2)=1$. We must show that $g_1$ or $g_2$ is a unit.

By Lemma~\ref{lem:clear}, there exist $N_1,N_2\in\mathbb{Z}_+$ with $g_i^{q^{N_i}}\in K[X]$. Put $N:=\max\{N_1,N_2,k,1\}$ and $G_i:=g_i^{q^N}$. Then $G_i\in K[X]$, and both are monic. We have
$$(G_1G_2)^{q^k}=(g_1g_2)^{q^{N+k}}=g^{q^{N+k}}=f^{q^N}=\bigl(f^{q^{N-k}}\bigr)^{q^k}.$$
Since $a\mapsto a^{q^k}$ is injective on $K[M_r]$, we obtain $G_1G_2=f^{q^{N-k}}$ in $K[X]$. As $K[X]$ is a UFD, $f$ is irreducible and $G_1,G_2,f$ are monic, there exist $e_1,e_2\in\mathbb{Z}_+$ with
$$G_1=f^{e_1},\qquad G_2=f^{e_2},\qquad e_1+e_2=q^{N-k}.$$
Since $f=g^{q^k}$, this gives $$g_i^{q^N}=g^{e_iq^k}\qquad(i=1,2).$$

Suppose $g_1$ is not a unit. Then $e_1\ge1$: otherwise $g_1^{q^N}=1=1^{q^N}$, so $g_1=1$ by injectivity. Apply Lemma~\ref{Lm2} to $g$ (recall that $g(0)\ne0$ and $g$ is not a $q$-th power) with $m=e_1q^k$, $h=g_1$ and $N$. It gives $q^N\mid e_1q^k$, that is, $q^{N-k}\mid e_1$. Since $1\le e_1\le q^{N-k}$, we get $e_1=q^{N-k}$ and $e_2=0$. Then $g_2^{q^N}=1$, so $g_2=1$ is a unit. Hence $g$ is irreducible in $K[M_r]$.\smallskip

Finally, $f=g^{q^k}$ is a finite product of atoms, so $f$ is atomic in $K[M_r]$.
\end{proof}

\begin{Co}\label{co:main}
Every nonzero element of $K[X]$ is atomic in $K[M_r]$.
\end{Co}

\begin{proof}
Let $0\ne f\in K[X]$. If $f$ is constant, it is a unit, hence atomic. Otherwise, since $K[X]$ is a UFD, write $f=c\,f_1\cdots f_n$ with $0\ne c\in K$ and $f_i\in K[X]$ irreducible. By Corollary~\ref{cor:kmax}, for each $i$ there are a maximal $k_i\in\mathbb{Z}_+$ and $g_i\in K[M_r]$ with $f_i=g_i^{q^{k_i}}$, and by Theorem~\ref{thm:main} each $g_i$ is an atom of $K[M_r]$. Hence $f=cg_1^{q^{k_1}}\,g_2^{q^{k_2}}\cdots g_n^{q^{k_n}}$ is an atomic factorization of $f$ in $ K[M_r]$.
\end{proof}

We end this section with a further consequence. Recall from \cite{BC15} that an integral domain $D$ is \emph{quasi-atomic} if for every nonzero nonunit $b\in D$ there is $a\in D$ such that $ab$ is atomic in $D$.

\begin{Co}\label{coend}
The Puiseux algebra $K[M_r]$ is quasi-atomic.
\end{Co}

\begin{proof}
Let $g$ be a nonzero nonunit element of $K[M_r]$. By Lemma~\ref{lem:clear}, there exists $N\in \Z_+$ such that $f:=g^{q^{N}}\in K[X]$. Put $a:=g^{q^N-1}$. Then $ag=f$ is atomic by Corollary~\ref{co:main}.
\end{proof}

\begin{rk}
Corollary~\ref{co:main} shows that $g^{q^N}$ is atomic for every nonzero nonunit $g\in K[M_r]$, but not that $g$ itself is atomic. We do not know whether $K[M_r]$ is atomic when $K$ is a perfect field of characteristic $q$, nor what happens when $q$ is not prime or $\operatorname{char}K\neq q$. The method of Section~\ref{sec:char0} does not apply in positive characteristic (Remark~\ref{rk:charl}).
\end{rk}

\section{Open questions}\label{sec:open}

In this section we discuss the BF-property for e-primitive elements beyond the case covered by Theorem~\ref{main2}. We begin with an example in positive characteristic.

\begin{Ep}\label{Ex:End}
Let $K$ be a finitely generated field of characteristic $\pi>0$, let $m\in\mathbb{N}$ with $\gcd(\pi,m)=1$, and let $f\in K[X]$ be the minimal polynomial over $K$ of a primitive $m$-th root of unity. Let $r=p/q$, and assume that $\gcd(\pi,q)=1$ and that every prime divisor of $q$ divides $m$. Fix $0\neq s\in M_r$, and let $\phi:=f(X^s)\in K[M_r]$ be the generalized polynomial obtained from $f$ (see \cite{BEJA}).

Let $G_r=\mathbb{Z}[1/q]$ be the quotient group of $M_r$. Since $\gcd(\pi,m)=\gcd(\pi,q)=1$, it follows from \cite[Proposition~4.8]{BEJAA} that $\phi$ is a product of $N$ prime elements of $K[G_r]$, for some $N\in\mathbb{N}$. Hence every factorization of $\phi$ into nonunits of $K[M_r]$ has length at most $N$. Indeed, each factor has order $0$, because $f(0)\neq0$. So it is not a monomial, and hence it is a nonunit of $K[G_r]$. By the uniqueness of prime factorizations, each factor is then associated to the product of a nonempty set of these $N$ primes, and distinct factors use disjoint sets. Therefore $\phi$ satisfies the BF-property in $K[M_r]$; in particular, $\phi$ is atomic in $K[M_r]$.

For instance, let $K=\mathbb{F}_3$, $m=10$ and $r=7/8$. Then $\gcd(3,10)=\gcd(3,8)=1$, and the only prime divisor $2$ of $q=8$ divides $10$. Moreover, $f(X)=X^4-X^3+X^2-X+1$: this is the $10$-th cyclotomic polynomial, which is irreducible over $\mathbb{F}_3$ because $3$ has order $4$ modulo $10$. Thus, for every $0\neq s\in M_{7/8}$, the element $X^{4s}-X^{3s}+X^{2s}-X^{s}+1$ satisfies the BF-property in $\mathbb{F}_3[M_{7/8}]$.
\end{Ep}

The element $\phi$ of Example~\ref{Ex:End} is e-primitive, since $\phi(0)=f(0)\neq0$ and no nonzero element of $M_r$ divides $0$. Since this particular element satisfies the BF-property, it is natural to ask whether the same holds for all e-primitive elements. As seen in the proof of Corollary~\ref{Co1}, establishing the BF-property for this class of elements is the crucial missing step: a positive answer to the following question would directly settle Conjecture~\ref{Conj:Gotti}. By Theorem~\ref{main2}, the answer is positive when $K$ is a finitely generated field of characteristic zero.

\begin{Qs}\label{Q:BF}
Let $K$ be any field. Is it true that every nonzero nonunit e-primitive element of $K[M_r]$ satisfies the BF-property?
\end{Qs}

Motivated by Question~\ref{Q:BF}, we shift our focus from the specific monoid $M_r$ to the broader class of monoids. We conclude the paper with the following general question.

\begin{Qs}\label{Q:Puiseux}
Let $K$ be any field, and let $M$ be any Puiseux (resp., reduced) monoid. For an e-primitive element $\phi\in K[M]$, are the following conditions equivalent?
\begin{enumerate}
\item[(i)] $\phi$ is atomic in $K[M]$;
\item[(ii)] $\phi$ satisfies the BF-property in $K[M]$.
\end{enumerate}
\end{Qs}

It is well known that the implication (ii)$\Rightarrow$(i) always holds, since the BF-property is stronger than atomicity. The converse implication, however, is highly nontrivial and often fails in general monoid algebras. The e-primitivity condition is meant to tame the behavior of the elements under consideration.

\end{document}